\documentclass[11pt,leqno]{article}

\usepackage{amsfonts,latexsym,amsmath,amssymb,amsthm}
\usepackage{lmodern,mathtools}
\usepackage{fullpage}
\usepackage{hyperref}
\usepackage{setspace}

\newtheorem{theorem}{Theorem}[section]
\newtheorem{lemma}[theorem]{Lemma}

\newtheorem{proposition}[theorem]{Proposition}
\newtheorem{corollary}[theorem]{Corollary}

\theoremstyle{definition}

\theoremstyle{remark}

\newtheorem*{note*}{Note}

\numberwithin{equation}{section}

\newcommand{\ls}{\leqslant}
\newcommand{\gr}{\geqslant}

\newcommand{\ip}[2]{\langle #1,#2\rangle}

\hypersetup{colorlinks=true,linkcolor=blue,citecolor=blue,urlcolor=blue}

\begin{document}
\small

\title{\bf Monotonicity of the expected number of vertices of random polytopes in arbitrary dimension}
\author{Minas Pafis and Natalia Tziotziou}
\date{}
\maketitle

\begin{abstract}\footnotesize
Let $K$ be a convex body in $\mathbb{R}^d$, and let $P_n$ be the convex hull of $n$ independent uniform points in $K$. For every $d\gr3$ and $n\gr d+1$, we prove
$$\mathbb{E} f_0(P_{n+1})-\mathbb{E} f_0(P_n)>2^{2-n}\sum_{j=0}^{d-2}\binom{n-2}{j}>0.$$
Together with the known planar result, this proves strict monotonicity of the expected number of vertices in every dimension $d\gr2$. The proof uses a lift-zonotope identity and a symmetry between complementary caps. These reduce the theorem to a differential inequality for the volume of the cap centroid body. We prove the required inequality by a slice-moment estimate and a scalar argument.
\end{abstract}

\section{Introduction}\label{section:1}

\noindent\textbf{\S~1.1. Random convex hulls and the monotonicity problem.}
Let $K$ be a convex body in $\mathbb{R}^d$. Let $X_1,X_2,\ldots$ be independent random points, uniformly distributed in $K$, and set
$$P_n=\operatorname{conv}\{X_1,\ldots,X_n\}.$$
For $n\gr d+1$, the random polytope $P_n$ is almost surely a full-dimensional simplicial polytope. We write $f_k(P_n)$ for the number of its $k$-dimensional faces, where $0\ls k\ls d-1$. R\'enyi and Sulanke studied random convex hulls in the plane~\cite{RS1,RS2}. Efron's identity relates the expected volume of $P_n$ to the expected number of vertices of $P_{n+1}$~\cite{Efron}. See the references~\cite{ReitznerSurvey,SchneiderWeil} for background.

By construction we have $P_n\subseteq P_{n+1}$, and hence $\operatorname{vol}_d(P_n)\ls \operatorname{vol}_d(P_{n+1})$. Face numbers need not increase for each realization: a new point outside $P_n$ can make existing vertices non-extreme. The question is whether, for every convex body $K$,
\begin{equation}\label{eq:fullquestion}
\mathbb{E} f_k(P_n)\ls \mathbb{E} f_k(P_{n+1}),\qquad 0\ls k\ls d-1,\quad n\gr d+1.
\end{equation}
Vu discussed the vertex case in his work on concentration~\cite[Section 8]{Vu}. Devillers, Glisse, Goaoc, Moroz and Reitzner proved the planar vertex case~\cite{DG}.  B\'ar\'any, Fradelizi, Goaoc, Hubard and Rote later listed the vertex question for uniform samples as open~\cite[Section 2.4]{BFGHR}. They also showed that monotonicity can fail for general probability measures, even in the plane. This failure shows that exchangeability alone does not imply monotonicity. The result below concerns uniform sampling from a convex body.

Known asymptotic estimates do not settle \eqref{eq:fullquestion}, which is a statement about every pair of consecutive sample sizes. For sufficiently smooth bodies with positive Gaussian curvature, expected face numbers grow on the order of $n^{(d-1)/(d+1)}$. For polytopal sampling bodies, they grow on the order of $(\log n)^{d-1}$. See~\cite{BL,Barany,BB,Reitzner}. In dimensions $d\gr3$, Devillers, Glisse, Goaoc, Moroz and Reitzner~\cite{DG} proved eventual facet monotonicity under a positive power-law asymptotic assumption on the expected number of facets. This includes sufficiently smooth bodies with positive curvature.

Monotonicity is also known for several special distributions. Beermann and Reitzner proved facet monotonicity for Gaussian samples and for uniform samples in balls~\cite{BR}. Bonnet, Grote, Temesv\'{a}ri, Th\"{a}le, Turchi and Wespi~\cite{Bonnet} gave criteria for strict facet monotonicity that apply to beta and beta-prime distributions. Kabluchko and Th\"ale proved monotonicity of all expected face numbers for Gaussian polytopes by using random projections of regular polytopes~\cite{KT}. Explicit expected face-number formulas are also known for beta-type models~\cite{KTZ,Kabluchko}. 

A different question asks whether the expected volume of a random simplex increases when the sampling body changes. This varies the sampling distribution, unlike \eqref{eq:fullquestion}, where $K$ is fixed. Counterexamples are known in dimensions at least four~\cite{Rademacher}; the three-dimensional case was studied by Kunis, Reichenwallner and Reitzner~\cite{KRR}.

Aiger proved strict monotonicity of all expected face numbers in dimension three and established the lower bound $(n-1)2^{2-n}$ for the expected vertex increment~\cite{Aiger}. Our proof follows his general strategy, using cap centroid bodies, an empirical lift zonotope, and a reduction to a pointwise cap inequality. While several steps extend naturally to arbitrary dimension, the geometric and scalar estimates require further arguments. We extend Aiger's slice-moment inequality by exploiting the joint concavity of a suitable quantile function, and obtain the required cap estimates by applying the Brunn--Minkowski inequality to truncated bodies in dimensions $d$ and $d+1$. We also extend his differential comparison for cumulative slice moments and replace the final three-dimensional scalar argument by an inequality valid for all $d\gr3$. The resulting lower bound can be expressed as a binomial tail.

\medskip

\noindent\textbf{\S~1.2. Main result.} For integers $d\gr3$ and $n\gr d+1$, let $X\sim\operatorname{Bin}(n-2,\tfrac12)$ and define
\begin{equation}\label{eq:L}
L_{n,d}=2^{2-n}\sum_{j=0}^{d-2}\binom{n-2}{j}=\mathbb{P}(X\ls d-2).
\end{equation}

\begin{theorem}\label{th:main} For every convex body $K$ in $\mathbb{R}^d$, $d\gr3$, and every integer $n\gr d+1$,
\begin{equation}\label{eq:main}
\mathbb{E} f_0(P_{n+1})-\mathbb{E} f_0(P_n)> L_{n,d}>0.
\end{equation}
Equivalently,
\begin{equation}\label{eq:missing}
(n+1)\mathbb{E}\operatorname{vol}_d(K\setminus P_n)-n\mathbb{E}\operatorname{vol}_d(K\setminus P_{n-1})>L_{n,d}\operatorname{vol}_d(K).
\end{equation}
\end{theorem}

The bound depends only on $n$ and $d$. For $d=3$, it is Aiger's bound. At $n=d+1$, it equals $1-2^{1-d}$. For fixed $d$, it is of order $n^{d-2}2^{-n}$ as $n\to\infty$.

\begin{corollary}\label{cor:allvertices}
For every $d\gr2$ and every convex body in $\mathbb{R}^d$, the function $n\mapsto\mathbb{E} f_0(P_n)$ is strictly increasing for $n\gr d+1$.
\end{corollary}
\begin{proof}
For $d=2$, this is the planar result of~\cite{DG}. For $d\gr3$, it follows from Theorem~\ref{th:main}.
\end{proof}

In dimension three, Euler's formula gives $f_1=3f_0-6$ and $f_2=2f_0-4$. Theorem~\ref{th:main} therefore implies monotonicity of the full expected face vector in dimension three. In dimensions $d\gr4$, the vertex count does not determine all face numbers.

\medskip
\noindent\textbf{\S~1.3. Proof outline.}
By affine invariance, assume that $\operatorname{vol}_d(K)=1$ and that the centroid of $K$ is zero. For $0<s<1$, let $B_s(K)$ be the convex hull of the centroids of the caps of volume $s$. Set
$$v(s)=\operatorname{vol}_d(B_s(K)),\qquad q_K(s)=s^d v(s).$$
The lift-zonotope identity in Section~\ref{sec:lift} gives
$$\mathbb{E}\operatorname{vol}_d(P_n)=(d+1)\binom{n}{d+1}\int_0^1(1-s)^{n-d-1}q_K(s)\,d s.$$
Lemma~\ref{lem:reg} gives $q_K(s)=q_K(1-s)$. Combining this symmetry with Efron's identity and integrating by parts gives Proposition~\ref{prop:fold}. That proposition reduces the theorem to
\begin{equation}\label{eq:targetQintro}
v(s)-sv'(s)<1,\qquad 0<s\ls1/2.
\end{equation}
Proposition~\ref{prop:radial} expresses $1-v(s)+sv'(s)$ as an integral over $S^{d-1}$. The cap moment inequality in Section~\ref{sec:cap} makes its integrand positive. We prove this inequality using a slice-moment bound, the concavity of suitable powers of truncated volumes, a comparison inequality for cumulative slice moments, and a scalar inequality.

\smallskip 

The paper is organized as follows. In Sections~\ref{sec:centroid}--\ref{sec:fold} we prove the identities and reduce the theorem to \eqref{eq:targetQintro}. In Sections~\ref{sec:cap}--\ref{sec:scalar} we prove the cap moment inequality. In Section~\ref{sec:end} we complete the proof. The main inequalities used are Brunn--Minkowski and H\"older's inequality; see~\cite{Gardner,Schneider}.

\section{Centroid bodies and radial differentiation}\label{sec:centroid}

We work in $\mathbb{R}^d$, which is equipped with the standard inner product $\langle\cdot,\cdot\rangle$. We write $\|\cdot\|_2$ for the corresponding Euclidean norm.
We denote by $B^d$ the Euclidean unit ball, while $S^{d-1}$ is the Euclidean unit sphere in $\mathbb{R}^d$ and $\sigma$ is its surface area measure. We write
$\operatorname{vol}_k$ for $k$-dimensional volume and
$\mathcal H^k$ for $k$-dimensional Hausdorff measure.
For $x\in\mathbb R$, we set $x_+=\max\{x,0\}$.

Throughout the proof we normalize the volume $\operatorname{vol}_d(K)=1$ and the centroid $\int_K y\,d y=0$. Such a normalization is possible by 
translation and dilation, and preserves all expected numbers of faces and normalized expected volumes. For any convex body $L$, we write 
$h_L(x)=\max_{y\in L}\ip{y}{x}$ for the support function. If $0\in\operatorname{int}(L)$, we write $\rho_L(\xi)=\max\{r:r\xi\in L\}$ for its 
radial function on $S^{d-1}$. The polar coordinate identity is
\begin{equation}\label{eq:polar}
\operatorname{vol}_d(L)=\frac1d\int_{S^{d-1}}\rho_L(\xi)^d\,d\sigma(\xi).
\end{equation}

For every $u\in S^{d-1}$, we define
$$W(u,t)=\operatorname{vol}_d(\{y\in K:\ip{y}{u}\gr t\}).$$
On $[-h_K(-u),h_K(u)]$, this is a continuous function, strictly decreasing from $1$ to $0$: hyperplanes have volume zero, and every open slab strictly between the extreme support levels intersects $\operatorname{int}(K)$ in a non-empty open set. Therefore, for every $s \in (0,1)$ there exists a unique $t(u,s)$ such that $W(u,t(u,s))=s$. We define the cap and its centroid by
$$C(u,s)=K\cap\{y:\ip{y}{u}\gr t(u,s)\},\qquad b(u,s)=\frac1s\int_{C(u,s)}y\,d y.$$
Set $B_s=B_s(K)=\operatorname{conv}\{b(u,s):u\in S^{d-1}\}$ and $h_s=h_{B_s}$. Recall that $v(s)=\operatorname{vol}_d(B_s)$ and $q_K(s)=s^dv(s)=\operatorname{vol}_d(sB_s)$. We first collect the regularity facts that we need.

\begin{lemma}\label{lem:reg}
For every $0<s<1$, the set $B_s$ is a convex body with $0\in\operatorname{int}(B_s)$ and $B_s\subseteq\operatorname{int}(K)$. The maps $(u,s)\mapsto t(u,s),b(u,s)$ are continuous. For every fixed $s$, the map $u\mapsto b(u,s)$ is a bijection from $S^{d-1}$ onto $\partial B_s$, and $u$ is the unique outer unit normal at $b(u,s)$. Moreover,
\begin{equation}\label{eq:support}
h_s(u)=\ip{b(u,s)}{u}=\frac1s\int_0^s t(u,\ell )\,d \ell >\max\{0,t(u,s)\},
\end{equation}
\begin{equation}\label{eq:sym}
(1-s)B_{1-s}=-sB_s,\qquad q_K(1-s)=q_K(s),
\end{equation}
and
\begin{equation}\label{eq:hprime}
\partial_s h_s(u)=\frac{t(u,s)-h_s(u)}s.
\end{equation}
\end{lemma}

\begin{proof}
Fix $s\in(0,1)$. We first establish continuity, then identify the support function of $B_s$, and finally prove the remaining claims.

For $(u,t)\in S^{d-1}\times\mathbb{R}$, we have
$$W(u,t)=\int_K \mathbf{1}_{\{\langle y,u\rangle\gr t\}}\,dy.$$
If $(u_j,t_j)\to(u,t)$, the indicators converge for every $y$ outside the hyperplane $\{y:\langle y,u\rangle=t\}$. This hyperplane has $d$-dimensional measure zero. By the dominated convergence theorem, $W(u_j,t_j)\longrightarrow W(u,t)$. Now, let $(u_j,s_j)\to(u,s)$ and set $t_j=t(u_j,s_j)$. Since $K$ is bounded, the sequence $(t_j)_j$ is bounded. Every convergent subsequence $t_{j_k}\to t_0$ satisfies
$$W(u,t_0)=\lim_{k\to\infty}W(u_{j_k},t_{j_k})=\lim_{k\to\infty}s_{j_k}=s.$$
The cut level with cap volume $s$ is unique, so $t_0=t(u,s)$. Every convergent subsequence has the same limit; hence $t_j\to t(u,s)$.

For $b$, applying the dominated convergence theorem to the coordinate integrals we get
$$\int_{C(u_j,s_j)}y\,dy\longrightarrow \int_{C(u,s)}y\,dy.$$
Indeed, the cap indicators converge outside the limiting cut hyperplane. Since $s_j\to s>0$, we see that
$$b(u_j,s_j)=\frac{1}{s_j}\int_{C(u_j,s_j)}y\,dy\longrightarrow \frac{1}{s}\int_{C(u,s)}y\,dy=b(u,s).$$
Thus $t$ and $b$ are jointly continuous.

Write $t=t(u,s)$ and $C=C(u,s)$. Let $A\subseteq K$ be a measurable set with $\operatorname{vol}_d(A)=s$. The sets 
$C\setminus A$ and $A\setminus C$ have equal volume. On the first set we have $\langle y,u\rangle\gr t$, and on the second $\langle y,u\rangle\ls t$. Therefore
\begin{align*}
\int_C\langle y,u\rangle\,dy-\int_A\langle y,u\rangle\,dy&=\int_{C\setminus A}\langle y,u\rangle\,dy-\int_{A\setminus C}\langle y,u\rangle\,dy\\
&\gr t\big(\operatorname{vol}_d(C\setminus A)-\operatorname{vol}_d(A\setminus C)\big)=0.
\end{align*}
The inequality is strict if $A$ and $C$ differ on a set of positive measure, because the cut hyperplane has measure zero. Thus, up to sets of measure zero, $C(u,s)$ uniquely maximizes $\int_A\langle y,u\rangle\,dy$ among sets of volume $s$.

If $u\neq v$, we claim that $C(u,s)$ and $C(v,s)$ differ on a set of positive measure. Denote by $H_u$ and $H_v$ the corresponding cutting hyperplanes. If $H_u=H_v$, then $u=-v$, which gives $$
C(u,s)\cup C(v,s)=K, \qquad
C(u,s)\cap C(v,s)=K\cap H_u,
$$ and we have the claim. If $H_u \neq H_v$, since $H_u$ intersects $\operatorname{int}(K)$, we may find $x\in (H_u\cap\operatorname{int}(K))\setminus H_v$. Now take $\varepsilon>0$ sufficiently small, such that $B(x,\varepsilon) \subseteq \operatorname{int}(K)$ and $B(x,\varepsilon)$ does not intersect $H_v$. This means that $C(u,s)$ contains exactly half of this ball and $C(v,s)$ either contains the whole ball, or does not intersect it, which proves the claim. 

Applying the strict maximizing property with $A=C(v,s)$ we get
\begin{equation}\label{eq:strict-support-comparison}\langle b(v,s),u\rangle<\langle b(u,s),u\rangle,\qquad v\neq u.
\end{equation}
The set $\{b(v,s):v\in S^{d-1}\}$ is compact by continuity. Its convex hull $B_s$ is compact, and
$h_s(u)=\max_{x\in B_s}\langle x,u\rangle=\langle b(u,s),u\rangle$. This proves the first equality in \eqref{eq:support} and shows that $b(u,s)$ is the unique point of $B_s$ maximizing $\langle\cdot,u\rangle$.

Let $X$ be uniformly distributed in $K$ and set $Y=\langle X,u\rangle$ and $S=W(u,Y)$. The distribution of $Y$ is continuous, and its tail function is strictly decreasing between the support endpoints. Hence $S$ is uniform on $(0,1)$, and $Y=t(u,S)$ almost surely. The cap event $\{ Y \gr t(u,s)\}$ is equal to $\{S\ls s\}$. Therefore,
$$\int_{C(u,s)}\langle y,u\rangle\,dy=\mathbb{E}\big[Y\mathbf{1}_{\{S\ls s\}}\big]=\int_0^s t(u,\ell )\,d\ell .$$
Dividing by $s$ and using $h_s(u)=\langle b(u,s),u\rangle$ we get
$$h_s(u)=\frac{1}{s}\int_0^s t(u,\ell )\,d\ell .$$
The average of $Y$ on the cap is strictly greater than $t(u,s)$, while the average on its complement is strictly less than $t(u,s)$. 
Since $\mathbb{E}Y=0$, we see that
$$h_s(u)>t(u,s)>\mathbb{E}[Y\mid S>s],\qquad s h_s(u)+(1-s)\mathbb{E}[Y\mid S>s]=0.$$
It follows that $h_s(u)>0$. The function $h_s$ is continuous on $S^{d-1}$, which is compact, so
$$c_s:=\min_{u\in S^{d-1}}h_s(u)>0.$$
Since $h_{c_s B^d}(u)=c_s\ls h_s(u)$ for every $u$, we get $c_sB^d\subseteq B_s$. Thus $0\in\operatorname{int}(B_s)$.

Suppose that $b(u,s)\in\partial K$. There exists a supporting unit vector $a$ at $b(u,s)$, so
$$\langle y,a\rangle\ls h_K(a)=\langle b(u,s),a\rangle,\qquad y\in K.$$
On the other hand, the definition of $b$ gives
$$\int_{C(u,s)}\big(h_K(a)-\langle y,a\rangle\big)\,dy=s\big(h_K(a)-\langle b(u,s),a\rangle\big)=0.$$
The integrand is non-negative, so it must vanish almost everywhere on $C(u,s)$. Then, we would have a set of volume $s>0$ contained in a hyperplane, 
which is impossible. Hence $b(u,s)\in\operatorname{int}(K)$ for every $u \in S^{d-1}$. Every point of $B_s$ is a finite convex combination of cap centroids. Since $\operatorname{int}(K)$ is convex, we must have
$$B_s\subseteq\operatorname{int}(K).$$
The body $B_s$ is full-dimensional, since it contains a ball. Every boundary point has a supporting unit normal, so every boundary point equals $b(u,s)$ for some $u \in S^{d-1}$. If a point had two distinct outer unit normals $u$ and $v$, it would be equal to both $b(u,s)$ and $b(v,s)$, contradicting \eqref{eq:strict-support-comparison}. Hence $u\mapsto b(u,s)$ is a bijection from $S^{d-1}$ onto $\partial B_s$, and $u$ is the unique outer unit normal at $b(u,s)$.

From
$$s h_s(u)=\int_0^s t(u,\ell )\,d\ell $$
and the continuity of $t$, the fundamental theorem of calculus gives
$$h_s(u)+s\,\partial_s h_s(u)=t(u,s),\qquad\partial_s h_s(u)=\frac{t(u,s)-h_s(u)}{s}.$$
The right-hand side is jointly continuous in $(u,s)$.

The caps $C(u,s)$ and $C(-u,1-s)$ partition $K$ up to their common cut hyperplane. Since $K$ has centroid zero, we have
$$s b(u,s)+(1-s)b(-u,1-s)=\int_K y\,dy=0.$$
Taking convex hulls over $u$ we get
$$(1-s)B_{1-s}=-sB_s.$$
Taking $d$-dimensional volumes we conclude that
$$(1-s)^d v(1-s)=s^d v(s),\qquad q_K(1-s)=q_K(s).$$
This completes the proof.
\end{proof}

For fixed $s$ and $u$, define $\lambda=\lambda(u,s)>1$ by $\lambda b(u,s)\in\partial K$. For every $\xi\in S^{d-1}$, let $u_s(\xi)$ be the unique outer unit normal to $B_s$ at the boundary point $\rho_{B_s}(\xi)\xi$.

\begin{proposition}\label{prop:radial}
The function $v(s)=\operatorname{vol}_d(B_s)$ is continuously differentiable on $(0,1)$. Set $Q(s)=v(s)-sv'(s)$. Then
\begin{equation}\label{eq:radial}
1-Q(s)=\frac1d\int_{S^{d-1}}\frac{\rho_{B_s}(\xi)^d}{h}
       \big[\lambda^d h-(d+1)h+dt\big]\,d\sigma(\xi),
\end{equation}
where $u=u_s(\xi)$, $h=h_s(u)$, $t=t(u,s)$, and $\lambda=\lambda(u,s)$ in the integrand.
\end{proposition}

\begin{proof}
Fix a compact interval $I\subseteq(0,1)$. By Lemma~\ref{lem:reg}, the support function $h_s$ is positive and continuous in $(u,s)$. Compactness of $S^{d-1}\times I$ gives constants $0<r<R<\infty$ such that
$$rB^d\subseteq B_s\subseteq RB^d,\qquad s\in I.$$
For $\xi\in S^{d-1}$, write $\rho_\xi(s)=\rho_{B_s}(\xi)$. The bounds above imply $r\ls\rho_\xi(s)\ls R$.

We first prove that $(\xi,s)\mapsto\rho_\xi(s)$ and $(\xi,s)\mapsto u_s(\xi)$ are continuous. Suppose $(\xi_j,s_j)\to(\xi,s)$. The sequences $\rho_{\xi_j}(s_j)$ and $u_{s_j}(\xi_j)$ lie in compact sets. Every convergent subsequence has a limit $(\rho,u)$ satisfying
$$b(u,s)=\rho\xi.$$
The ray $\{\ell \xi:\ell \gr0\}$ meets $\partial B_s$ at exactly one point, because $0\in\operatorname{int}(B_s)$. The outer unit normal at that point is unique by Lemma~\ref{lem:reg}. Thus $\rho=\rho_\xi(s)$ and $u=u_s(\xi)$. Every convergent subsequence has this limit, which proves joint continuity.

Fix $s_0\in I$ and $\xi\in S^{d-1}$. Write
$$u_0=u_{s_0}(\xi),\qquad u=u_s(\xi),\qquad \rho_0=\rho_\xi(s_0),\qquad \rho=\rho_\xi(s).$$
At the corresponding radial boundary points, the support equalities are
$$h_s(u)=\rho\langle\xi,u\rangle,\qquad h_{s_0}(u_0)=\rho_0\langle\xi,u_0\rangle.$$
For every convex body $B$ containing the origin in its interior, we have $h_B(u)\gr\rho_B(\xi)\langle\xi,u\rangle$. 
Applying this at $B_s$ and $B_{s_0}$ we get
$$\frac{h_s(u)-h_{s_0}(u)}{\langle\xi,u\rangle} \ls \rho-\rho_0\ls \frac{h_s(u_0)-h_{s_0}(u_0)}{\langle\xi,u_0\rangle}.$$
The denominators are positive, since $h_s(u)>0$ and $h_{s_0}(u_0)>0$.

As $s\to s_0$, continuity gives $u\to u_0$. By the fundamental theorem of calculus and the joint continuity of $\partial_s h_s(u)$ from \eqref{eq:hprime},
$$\frac{h_s(u)-h_{s_0}(u)}{s-s_0}\longrightarrow \partial_s h_{s_0}(u_0),\qquad
\frac{h_s(u_0)-h_{s_0}(u_0)}{s-s_0}\longrightarrow \partial_s h_{s_0}(u_0).$$
After division by $s-s_0$ (with the inequalities reversed when $s<s_0$), both bounds converge to the same value:
$$\frac{\partial_s h_{s_0}(u_0)}{\langle\xi,u_0\rangle}.$$
Hence $\partial_s\rho_\xi(s_0)$ exists. Since
$$\langle\xi,u_0\rangle=\frac{h_{s_0}(u_0)}{\rho_\xi(s_0)},$$
formula \eqref{eq:hprime} gives
\begin{equation}\label{eq:rprime}
\partial_s\rho_\xi(s)=\frac{\rho_\xi(s)}{s}\frac{t(u_s(\xi),s)-h_s(u_s(\xi))}{h_s(u_s(\xi))}.
\end{equation}
The right-hand side is continuous and bounded on $S^{d-1}\times I$. Differentiating the polar-coordinate formula \eqref{eq:polar} under the integral is therefore justified, and yields
\begin{align}\label{eq:Q-integral-representation}
Q(s)&=v(s)-sv'(s)\\
\nonumber &=\frac1d\int_{S^{d-1}}\rho_\xi(s)^d\frac{(d+1)h_s(u_s(\xi))-d t(u_s(\xi),s)}{h_s(u_s(\xi))}\,d\sigma(\xi).
\end{align}
Finally, $\rho_K(\xi)=\lambda(u_s(\xi),s)\rho_\xi(s)$. Subtracting \eqref{eq:Q-integral-representation} from
$$1=\operatorname{vol}_d(K)=\frac1d\int_{S^{d-1}}\lambda(u_s(\xi),s)^d\rho_\xi(s)^d\,d\sigma(\xi)$$
proves \eqref{eq:radial}.
\end{proof}

\section{The lift-zonotope identity}\label{sec:lift}

Write $V_n=\mathbb{E}\operatorname{vol}_d(P_n)$. Clearly, $V_n=0$ for $n \ls d$. Since the distribution of the random points is absolutely continuous, almost surely any $d+1$ are in general position, i.e. they are affinely independent. In particular, for $n \gr d+1$ the polytope $P_n$ is full-dimensional and simplicial.

\begin{lemma}[Efron's identity]\label{lem:efron}
For $n\gr d+1$, if $\Delta_n=\mathbb{E} f_0(P_{n+1})-\mathbb{E} f_0(P_n)$, then
\begin{equation}\label{eq:efron}
\mathbb{E} f_0(P_n)=n(1-V_{n-1}),\qquad \Delta_n=1-(n+1)V_n+nV_{n-1}.
\end{equation}
\end{lemma}

\begin{proof}For $1\ls i\ls n$, set
$$P^{(i)}=\operatorname{conv}\{X_j: 1 \ls j \ls n,\,j\ne i\},\qquad I_i=\mathbf{1}_{\{X_i\notin P^{(i)}\}}.$$
General position implies that $X_i$ is a vertex of $P_n$ exactly when $I_i=1$. Hence
$$f_0(P_n)=\sum_{i=1}^n I_i.$$
Condition on all sample points except $X_i$. Since $X_i$ is independent and uniformly distributed on $K$,
$$\mathbb{E}[I_i\mid (X_j)_{j\ne i}]=\int_K\mathbf{1}_{\{x\notin P^{(i)}\}}\,dx=1-\operatorname{vol}_d(P^{(i)}).$$
The random polytope $P^{(i)}$ has the same distribution as $P_{n-1}$. Taking expectations and summing over $i$ we get
$$\mathbb{E}f_0(P_n)=\sum_{i=1}^n\mathbb{E}I_i=n\bigl(1-V_{n-1}\bigr).$$
Applying this identity at $n+1$ and at $n$ we obtain the second equality in \eqref{eq:efron}.
\end{proof}
This identity goes back to Efron \cite{Efron}. Extensions to moments and distributional relations are developed in \cite{Buchta,BuchtaDual}.

Before we proceed, we recall some basic facts about zonotopes and zonoids (see e.g.~\cite{Schneider}). A zonotope in $\mathbb{R}^m$
is a Minkowski sum of finitely many line segments. Up to translation, it can be written as
$$Z=\left\{\sum_{i=1}^N c_i g_i:0\ls c_i\ls1\right\},$$
where $g_1,\ldots,g_N\in\mathbb{R}^m$ are its generators. If the generators $g_1,\ldots,g_N$ are linearly independent,
then $Z$ is called a parallelotope. Since $Z$ is a linear image of the unit cube $[0,1]^N$,
it is a polytope. Its support function is given by
$$h_Z(u)=\sum_{i=1}^N\langle g_i,u\rangle_+,\qquad u\in\mathbb{R}^m.$$
A zonoid is a Hausdorff limit of zonotopes. In particular, every zonoid is a compact and convex set. Recall also that convergence in the Hausdorff metric of compact convex sets is equivalent to uniform convergence of their support functions on the unit sphere.

The following identity is obtained by considering the lift zonotope associated with the random sample. For background
on lift zonoids, see~\cite{KM}.

Recall that $q_K(s)=\operatorname{vol}_d(sB_s)=s^dv(s)$, where $v(s)=\operatorname{vol}_d(B_s)$.

\begin{proposition}\label{prop:lift}
For $n\gr d+1$,
\begin{equation}\label{eq:lift}
V_n=(d+1)\binom{n}{d+1}\int_0^1(1-s)^{n-d-1}q_K(s)\,d s.
\end{equation}
\end{proposition}

\begin{proof}
Write $p=n-d$. We first express $V_n$ as a sum over the facets of $P_n$. Let $I\subseteq\{1,\ldots,n\}$ have $d$ elements. Almost surely, the vectors $X_i$, $i\in I$, are linearly
independent, so their affine hull does not contain the origin. On this event, choose the unit normal $u_I$ and the cut level $t_I>0$ of their affine hull. Set
$$J_I=\left|\det(X_i:i\in I)\right|,\qquad W_I=\operatorname{vol}_d(\{y\in K:\langle y,u_I\rangle\gr t_I\}).$$
For a simplicial polytope, the divergence theorem applied to the vector field $y\mapsto y/d$ gives 
$$\operatorname{vol}_d(P_n)=\sum_{F\text{ facet}}\frac{1}{d}\int_F\langle y,n_F\rangle\,d\mathcal{H}^{d-1}(y),$$
where $n_F$ is the outer unit normal to $F$. Whenever $F_I=\operatorname{conv}\{X_i:i\in I\}$ is a facet
of $P_n$, its supporting hyperplane has equation $\langle y,u_I\rangle=t_I$ and $u_I=\pm n_{F_I}$. Hence
$$\left|\frac1d\int_{F_I}\langle y,n_{F_I}\rangle\,d\mathcal{H}^{d-1}(y)\right|=\frac{t_I}{d}\mathcal{H}^{d-1}(F_I)=\frac{J_I}{d!}.$$
The sign is positive if all remaining points satisfy $\langle X_j,u_I\rangle<t_I$, and negative if all satisfy $\langle X_j,u_I\rangle>t_I$. Thus
$$\operatorname{vol}_d(P_n)=\frac{1}{d!}\sum_{|I|=d}J_I\left(\mathbf{1}_{\{\langle X_j,u_I\rangle<t_I\ \forall j\notin I\}}
-\mathbf{1}_{\{\langle X_j,u_I\rangle>t_I\ \forall j\notin I\}}\right).$$
Conditional on the points indexed by $I$, the two events in the summand have probabilities $(1-W_I)^p$ and $W_I^p$, respectively. Therefore, exchangeability gives
\begin{equation}\label{eq:pyramids}
V_n=\frac{\binom{n}{d}}{d!}\mathbb{E}\left[J\big((1-W)^p-W^p\big)\right],
\end{equation}
where $J=J_I$ and $W=W_I$ for $I=\{1,\ldots,d\}$.

We next express the same expectation in terms of the empirical lift zonotope. For $N\gr d+1$, set
$$Z_N=\left\{\frac1N\sum_{i=1}^N c_i(1,X_i):0\ls c_i\ls1\right\}\subseteq [0,1]\times K,$$
and write $g_i=N^{-1}(1,X_i)$ for its generators. We will apply the divergence theorem to $Z_N$, so we first describe its facets.

Fix a realization of the sample in general position such that $J_I>0$ for every $I\subseteq\{1,\ldots,N\}$ with $|I|=d$.
For every such $I$, set
$$I_+=\{j\notin I:\langle X_j,u_I\rangle>t_I\},\qquad I_-=\{j\notin I:\langle X_j,u_I\rangle<t_I\}.$$
Write $B_I=|I_+|$, so that $|I_-|=N-d-B_I$. Consider the linear functional $\mathcal L_I(s,z)=-t_Is+\langle z,u_I\rangle$. Since
$$\mathcal L_I(g_i)=\frac1N(\langle X_i,u_I\rangle-t_I),$$
we see that $\mathcal L_I(g_i)>0$  for $i\in I_+$, while $\mathcal L_I(g_i)<0$  for $i\in I_-$ and $\mathcal L_I(g_i)=0$  for $i\in I$.
Therefore, maximizing
$$\mathcal L_I\left(\sum_{i=1}^N c_i g_i\right)=\sum_{i=1}^N c_i\mathcal L_I(g_i)$$
over $0\ls c_i\ls1$, we obtain the face
$$F_I^-=\left\{\sum_{j\in I_+}g_j+\sum_{i\in I}\alpha _i g_i:\alpha \in[0,1]^I\right\}.$$
Similarly, maximizing $-\mathcal L_I$ gives the opposite face
$$F_I^+=\left\{\sum_{j\in I_-}g_j+\sum_{i\in I}\alpha _i g_i:\alpha \in[0,1]^I\right\}.$$
Since the vectors $g_i$, $i\in I$, are linearly independent, both faces are facets of $Z_N$. Their outer unit normals are
$$n_I^-=\frac{(-t_I,u_I)}{\sqrt{1+t_I^2}},\qquad n_I^+=-n_I^-,$$
and the first coordinates of their corresponding points are
$$s_-(\alpha )=\frac{B_I+\sum_{i\in I}\alpha _i}{N},\qquad s_+(\alpha )=\frac{N-d-B_I+\sum_{i\in I}\alpha _i}{N}.$$
Conversely, if a non-zero linear functional $\mathcal L$ attains its maximum over $Z_N$ on a facet $F$, the preceding argument shows
that the generators belonging to $\operatorname{ker}\mathcal L$ span a $d$-dimensional subspace. Since any $d+1$ generators are linearly independent
by general position, exactly $d$ of them belong to $\ker\mathcal L$. Denoting their index set by $I$, we obtain
$\ker\mathcal L=\ker\mathcal L_I$, and hence $F=F_I^-$ or $F=F_I^+$.

Now let $e_0=(1,0,\ldots,0)\in\mathbb R^{d+1}$ and consider the vector field $G(s,z)=-(1-s)^pe_0$. Since
$\operatorname{div}G(s,z)=p(1-s)^{p-1}$, the divergence theorem gives
$$\int_{Z_N}p(1-s)^{p-1}\,ds\,dz=-\sum_{F\text{ facet of }Z_N}\langle n_F,e_0\rangle\int_F(1-s)^p\,d\mathcal H^d.$$
Observe that $F_I^\pm$ is a translate of the parallelotope generated by $g_i$, $i\in I$. Computing the volume of the
$(d+1)$-dimensional parallelotope generated by these vectors and $e_0$ in two ways, we get
$$|\langle n_I^\pm,e_0\rangle|\,\mathcal H^d(F_I^\pm)=\left|\det(e_0,g_i:i\in I)\right|=\frac{J_I}{N^d}.$$
Since the above parametrizations of $F_I^\pm$ are affine, their Jacobians are equal to $\mathcal H^d(F_I^\pm)$. Thus
$$\int_{F_I^\pm}(1-s)^p\,d\mathcal H^d=\mathcal H^d(F_I^\pm)\int_{[0,1]^I}(1-s_\pm(\alpha ))^p\,d\alpha .$$ 
Recalling that $\langle n_I^-,e_0\rangle<0$ and $\langle n_I^+,e_0\rangle>0$, we conclude that
\begin{equation}\label{eq:finite}
\int_{Z_N}p(1-s)^{p-1}\,ds\,dz=\frac1{N^d}\sum_{|I|=d}J_I\int_{[0,1]^I}\big[(1-s_-(\alpha ))^p-(1-s_+(\alpha ))^p\big]\,d\alpha .
\end{equation}
We take expectations in \eqref{eq:finite} and let $N\to\infty$. By exchangeability, setting $I=\{1,\ldots,d\}$, we get
$$\mathbb E\int_{Z_N}p(1-s)^{p-1}\,ds\,dz=\frac1{N^d}\binom{N}{d}\mathbb E\left[J_I\int_{[0,1]^I}
\big[(1-s_-(\alpha ))^p-(1-s_+(\alpha ))^p\big]\,d\alpha \right].$$
Conditionally on $X_1,\ldots,X_d$, the strong law of large numbers gives
$$\frac{B_I}{N}=\frac1N\sum_{j=d+1}^N\mathbf 1_{\{\langle X_j,u_I\rangle>t_I\}}\longrightarrow W_I\qquad\text{almost surely}.$$
Hence $s_-(\alpha )\to W_I$ and $s_+(\alpha )\to1-W_I$, almost surely, uniformly in $\alpha \in[0,1]^I$. It follows that
$$\int_{[0,1]^I}\big[(1-s_-(\alpha ))^p-(1-s_+(\alpha ))^p\big]\,d\alpha \longrightarrow (1-W_I)^p-W_I^p
\qquad\text{almost surely}.$$
Since the integral is bounded in absolute value by $1$, $J_I$ is bounded by the compactness of $K$ and
$N^{-d}\binom{N}{d}\to1/d!$, as $N \to \infty$, the dominated convergence theorem and \eqref{eq:pyramids} yield
\begin{equation}\label{eq:limit-zonotope}
\lim_{N\to\infty}\mathbb E\int_{Z_N}p(1-s)^{p-1}\,ds\,dz=\frac1{d!}\mathbb E\big[J((1-W)^p-W^p)\big]=\frac{V_n}{\binom{n}{d}}.
\end{equation}
On the other hand, consider the lift zonoid
$$Z=\overline{\left\{\int_K f(y)(1,y)\,dy \mid f:K\to[0,1]\text{ measurable}\right\}}.$$
We claim that $Z_N\to Z$ almost surely in the Hausdorff metric. Indeed, for every $(t,u)\in \mathbb{R}^{d+1}$, we have
$$h_{Z_N}(t,u)=\frac1N\sum_{i=1}^N(t+\langle X_i,u\rangle)_+,\qquad
h_Z(t,u)=\int_K(t+\langle y,u\rangle)_+\,dy,$$
where the second equality follows by choosing $f(y)=\mathbf 1_{\{t+\langle y,u\rangle\gr0\}}$. By the strong law of large numbers,
$h_{Z_N}\to h_Z$ almost surely on a countable dense subset of $S^d$. Since all these support functions are Lipschitz
with a common Lipschitz constant $\max_{y\in K}\|(1,y)\|_2$, the convergence is uniform on $S^d$, proving the claim.

We next show that, for every $0<s<1$,
$$Z(s):=\{z:(s,z)\in Z\}=sB_s.$$
Indeed, taking $f=\mathbf 1_{C(u,s)}$ in the definition of $Z$, we obtain $(s,sb(u,s))\in Z$ for every $u\in S^{d-1}$.
By convexity, $sB_s\subseteq Z(s)$. Conversely, if $z\in Z(s)$, then for every $u\in S^{d-1}$, setting $t=t(u,s)$ and using \eqref{eq:support}, we have
\begin{align*}
\langle z,u\rangle &\ls st+h_Z(-t,u)=st+\int_{C(u,s)}(\langle y,u\rangle-t)\,dy\\
&=sh_s(u).
\end{align*}
Thus $z\in sB_s$, proving the reverse inclusion.

Since $sB_s$ has non-empty interior in $\mathbb R^d$ for every $0<s<1$, the sections at two distinct levels show that $Z$ is full-dimensional.
Finally, by convexity and Hausdorff convergence, $\mathbf 1_{Z_N}\to\mathbf 1_Z$ almost surely outside
$\partial Z$, which has Lebesgue measure zero. Since $Z_N\subseteq[0,1]\times K$, the dominated convergence
theorem, Tonelli's theorem and \eqref{eq:limit-zonotope} give
\begin{align*}
\frac{V_n}{\binom{n}{d}} &=\lim_{N\to\infty}\mathbb E\int_{Z_N}p(1-s)^{p-1}\,ds\,dz=\int_Z p(1-s)^{p-1}\,ds\,dz\\
&=p\int_0^1(1-s)^{p-1}\operatorname{vol}_d(sB_s)\,ds=p\int_0^1(1-s)^{p-1}q_K(s)\,ds.
\end{align*}
Recalling that $p=n-d$ and
$$(n-d)\binom{n}{d}=(d+1)\binom{n}{d+1},$$
we obtain \eqref{eq:lift}.
\end{proof}

\section{Reduction to cap volumes at most one half}\label{sec:fold}

Recall the notation
$$\Delta_n=\mathbb E f_0(P_{n+1})-\mathbb E f_0(P_n),\qquad V_n=\mathbb E\operatorname{vol}_d(P_n),$$
and $Q(s)=v(s)-sv'(s)$, where $v(s)=\operatorname{vol}_d(B_s)$. The lower bound $L_{n,d}$ is defined in \eqref{eq:L}.
The next proposition reduces the proof of Theorem~\ref{th:main} to showing that $Q(s)<1$ for every $0<s\ls1/2$.

\begin{proposition}\label{prop:fold}
For $n\gr d+1$, define $C_{n,d}=(d+1)\binom{n}{d+1}$ and
\begin{equation}\label{eq:kernel}
\kappa_{n,d}(s)=s^d(1-s)^{n-d-1}+s^{n-1}-\frac{n-d-1}{n}s^{n-2}.
\end{equation}
Then $\kappa_{n,d}(s)>0$ for $0<s\ls1/2$, and
\begin{equation}\label{eq:deltaidentity}
\Delta_n=L_{n,d}+2^{1-n}\binom{n-1}{d}\big[1-Q(\tfrac{1}{2})\big]+C_{n,d}\int_0^{1/2}\kappa_{n,d}(s)[1-Q(s)]\,ds.
\end{equation}
In particular, if $Q(s)<1$ on $(0,1/2]$, then $\Delta_n>L_{n,d}$.
\end{proposition}

\begin{proof}By \eqref{eq:sym} and \eqref{eq:lift}, for $m\gr d+1$,
$$V_m=C_{m,d}\int_0^{1/2}[(1-s)^{m-d-1}+s^{m-d-1}]s^dv(s)\,d s.$$
Set $G(s)=s^2\kappa_{n,d}(s)$. For $n\gr d+2$, differentiation gives
$$G'(s)=s^{d+1}\big[(n+1)((1-s)^{n-d-1}+s^{n-d-1})-(n-d-1)((1-s)^{n-d-2}+s^{n-d-2})\big].$$
The relation $nC_{n-1,d}=(n-d-1)C_{n,d}$ implies
\begin{equation}\label{eq:gint}
(n+1)V_n-nV_{n-1}=C_{n,d}\int_0^{1/2}G'(s)\frac{v(s)}s\,d s.
\end{equation}
For $n=d+1$, we have $\kappa_{n,d}(s)=2s^d>0$,
$G(s)=2s^{d+2}$ and $V_{n-1}=0$, so \eqref{eq:gint}
also holds in this case. For $n\gr d+2$, rewrite $\kappa_{n,d}$ as
$$\kappa_{n,d}(s)=s^d(1-s)[(1-s)^{n-d-2}-s^{n-d-2}]+\frac{d+1}{n}s^{n-2}>0.$$
Since $q_K(s)=q_K(1-s)$, differentiability gives $q_K'(1/2)=0$. As $q_K(s)=s^dv(s)$,
$$0=q_K'(1/2)=d(1/2)^{d-1}v(1/2)+(1/2)^dv'(1/2),$$
so $s v'(s)=-d v(s)$ at $s=1/2$, and hence $Q(1/2)=(d+1)v(1/2)$. Direct substitution in $\kappa_{n,d}$ gives
$$G(1/2)=\frac{(d+1)2^{-n}}{n}.$$
Also,
$$\left(\frac{v(s)}s\right)'=\frac{sv'(s)-v(s)}{s^2}=-\frac{Q(s)}{s^2}.$$
Recall \eqref{eq:efron}. Using $G(s)=s^2\kappa_{n,d}(s)$, integration by parts in \eqref{eq:gint} gives
\begin{align}\label{eq:preconstant}
\Delta_n &=1-C_{n,d}\left[\frac{G(1/2)}{1/2}v(1/2)+\int_0^{1/2}\kappa_{n,d}(s)Q(s)\,d s\right]\\
\nonumber &=1-C_{n,d}\left[\frac{2^{1-n}}n Q(\tfrac{1}{2})+\int_0^{1/2}\kappa_{n,d}(s)Q(s)\,d s\right].
\end{align}
Here the integration by parts is justified by first integrating on $[\varepsilon,1/2]$ and then letting $\varepsilon\to 0^+$,
because $0<v(s)\ls1$ and $G(s)/s=O(s^{d+1})$ as $s\to0^+$.

It remains to show that
\begin{equation}\label{eq:constant}
1-C_{n,d}\left[\frac{2^{1-n}}n+\int_0^{1/2}\kappa_{n,d}(s)\,ds\right]=L_{n,d}.
\end{equation}
Set
$$A_{n,d}=2^{-n}\sum_{j=0}^d\binom{n}{j}.$$
Observing that
$$\frac{d}{ds}\left(\sum_{j=0}^d\binom{n}{j} s^j(1-s)^{n-j}\right)=-C_{n,d}s^d(1-s)^{n-d-1},$$
and integrating over $[0,1/2]$, we obtain
$$1-C_{n,d}\int_0^{1/2}s^d(1-s)^{n-d-1}\,ds=A_{n,d}.$$
Thus, using \eqref{eq:kernel} and recalling that $C_{n,d}/n=\binom{n-1}{d}$, we obtain
$$1-C_{n,d}\left[\frac{2^{1-n}}n+\int_0^{1/2}\kappa_{n,d}(s)\,ds\right]=A_{n,d}-2^{-n}\binom{n-1}{d}-2^{1-n}\binom{n-2}{d-1}.$$
On the other hand, by Pascal's identity,
$$A_{n,d}=A_{n-1,d-1}+2^{-n}\binom{n-1}{d}.$$
Applying this identity twice, we conclude that the last expression equals $A_{n-2,d-2}$, which is exactly $L_{n,d}$. This proves \eqref{eq:constant}. Combining \eqref{eq:preconstant} and \eqref{eq:constant}, we obtain \eqref{eq:deltaidentity}.
\end{proof}

\section{The geometric cap inequality}\label{sec:cap}

By Proposition~\ref{prop:radial}, it suffices for the main theorem to prove the following inequality for $0<s\ls1/2$. In fact, we establish it for every $u\in S^{d-1}$ and $0<s<1$:
\begin{equation}\label{eq:radialgoal}
\lambda(u,s)^d h_s(u)>(d+1)h_s(u)-dt(u,s).
\end{equation}
We use the following cap lemma for two normalized affine functionals.

\begin{proposition}\label{prop:cap}
Fix $d \gr 3$. Let $L\subseteq\mathbb{R}^d$ be a convex body of volume one, and let $U,V$ be affine functionals that are not constant, 
with $V\gr0$ on $L$. Assume that
$$\int_L U(y)\,d y=\int_L V(y)\,d y=1.$$
Let $C=L\cap\{U\ls\tau\}$ be a cap of volume $s\in(0,1)$ satisfying
$$s^{-1}\int_C U(y)\,d y=s^{-1}\int_C V(y)\,d y=\delta,\qquad 0<\delta<1.$$
With $x=1-\delta$, we have
\begin{equation}\label{eq:capgoal}
\tau-\delta<\frac{1-x^d}{d x^{d-1}}.
\end{equation}
\end{proposition}

We derive \eqref{eq:radialgoal} from Proposition~\ref{prop:cap}. Fix $u \in S^{d-1}$ and $0<s<1$, and write
$$h=h_s(u),\qquad t_0=t(u,s),\qquad b=b(u,s),\qquad z=\lambda b\in\partial K.$$
Choose an outer unit normal $\nu$ to $K$ at $z$. We apply the proposition directly to $L=K$ with
$$U(y)=1-\frac{\langle y,u\rangle}{\lambda h},\qquad V(y)=1-\frac{\langle y,\nu\rangle}{h_K(\nu)},\qquad \tau=1-\frac{t_0}{\lambda h}.$$
Then $V\gr0$ on $K$ and $C(u,s)=K\cap\{U\ls\tau\}$. Since the centroid of $K$ is zero, we have 
$$\int_K U(y)\,d y=\int_K V(y)\,d y=1.$$
By \eqref{eq:support} and the definition of $\nu$ we have $\langle b,u\rangle=h$ and $\lambda\langle b,\nu\rangle=h_K(\nu)$. It follows that
$$s^{-1}\int_{C(u,s)} U(y)\,d y=s^{-1}\int_{C(u,s)} V(y)\,d y=1-\lambda^{-1}=\delta\in(0,1).$$
With $x=\lambda^{-1}$, inequality \eqref{eq:capgoal} gives
$$\frac{h-t_0}{\lambda h}<\frac{\lambda^d-1}{d\lambda},$$
which is precisely \eqref{eq:radialgoal}. It remains to prove Proposition~\ref{prop:cap}.

\medskip

\noindent\textbf{\S~5.1. Slicing and a coupled lower bound for moments.}
In the setting of Proposition~\ref{prop:cap}, let $a_1=\min_L U$, $a_2=\max_L U$. The cut level satisfies $a_1<\tau<a_2$. Let $A(t)$ be the $(d-1)$-dimensional slice volume at level $U=t$, multiplied by the constant coarea factor $J_U=\|\nabla U\|_2^{-1}$. For $a_1<t<a_2$ define
$$f(t)=A(t)^{1/(d-1)},\qquad M(t)=J_U\int_{L\cap\{U=t\}} V(y)\,d\mathcal H^{d-1}(y),\qquad m(t)=\frac{M(t)}{A(t)}.$$
The slices are full-dimensional within their affine hyperplanes for every $a_1<t<a_2$, and thus $A(t)>0$. 
Since $V\gr0$ on $L$, we also get $M(t)\gr0$. The coarea formula gives, for every integrable function $\varphi$ and every measurable $E\subseteq(a_1,a_2)$,
$$\int_L\varphi(U(y))\,dy=\int_{a_1}^{a_2}\varphi(t)f(t)^{d-1}\,dt,\qquad\int_{L\cap\{U\in E\}}V(y)\,dy=\int_E M(t)\,dt.$$
Applying these identities to $E=(a_1,\tau)$ and $E=(a_1,a_2)$ we get
\begin{equation}\label{eq:moments}
\begin{gathered}
\int_{a_1}^\tau f(t)^{d-1}\,dt=s,\qquad \int_{a_1}^{a_2} f(t)^{d-1}\,dt=1,\\
\int_{a_1}^\tau t f(t)^{d-1}\,d t=\int_{a_1}^\tau M(t)\,d t=s\delta,\\
\int_{a_1}^{a_2} t f(t)^{d-1}\,d t=\int_{a_1}^{a_2} M(t)\,d t=1.
\end{gathered}
\end{equation}
In addition, $\delta<\tau$, because $C$ has positive volume and is not supported on its cut hyperplane.

The following result extends the slice inequality used in \cite[Lemma 5.2]{Aiger}.

\begin{lemma}\label{lem:coupling}
Fix $d \gr 3$. Let $L\subseteq\mathbb{R}^d$ be a convex body and $U, V$ be affine functionals that are not constant, with $V \gr 0$ on $L$. Set $a_1=\min_L U$, $a_2=\max_L U$, and define $f,M,m$ as above. Then $f$ is concave on $(a_1,a_2)$, and $M$ is continuous there. For $t_0,t_1\in(a_1,a_2)$, $0<\beta<1$, and $t_\beta=(1-\beta)t_0+\beta t_1$,
\begin{equation}\label{eq:coupling}
M(t_\beta)\gr [(1-\beta)f(t_0)+\beta f(t_1)]^{d-1}\cdot[(1-\beta)m(t_0)+\beta m(t_1)].
\end{equation}
\end{lemma}

\begin{proof}
The Brunn--Minkowski inequality in dimension $d-1$ gives the concavity of $f$. For $v \gr 0$ let
$$S_t(v)=L\cap\{U=t,\ V\gr v\},\qquad H_t(v)=J_U\mathcal H^{d-1}(S_t(v)).$$
If $a_1<t<a_2$ and $0<r<f(t)$, define
$$T(t,r)=\max\{v\gr0:H_t(v)\gr r^{d-1}\}.$$
The maximum exists since $H_t(0)=f(t)^{d-1}$, $V$ is bounded on $L$, and $H_t$ is left-continuous on $(0,+\infty)$.

The domain $D=\{(t,r):a_1<t<a_2,\ 0<r<f(t)\}$ is open and convex by continuity and concavity of $f$. The key observation is that $T$ is jointly concave on $D$. Indeed, let $t_0,t_1 \in(a_1,a_2)$. For $i=0,1$ let $r_i \in(0,f(t_i))$, set $v_i =T(t_i,r_i)$ and write for $\beta \in(0,1)$ $$r_\beta=(1-\beta)r_0+\beta r_1, \qquad v_\beta=(1-\beta)v_0+\beta v_1.$$ 
Since $U,V$ are affine,
$$(1-\beta)S_{t_0}(v_0)+\beta S_{t_1}(v_1)\subseteq S_{t_\beta}(v_\beta).$$
Then, the Brunn--Minkowski inequality gives $H_{t_\beta}(v_\beta)^{1/(d-1)}\gr r_\beta$, which implies $T(t_\beta,r_\beta)\gr v_\beta$.

In particular, $T$ is continuous on $D$, as a finite concave function on an open convex set. For $v\gr0$, the inequality $T(t,r)\gr v$ is equivalent to $r^{d-1}\ls H_t(v)$. Considering this equivalence and using Tonelli's theorem twice we get
\begin{equation}\label{eq:M-double-tonelli}
M(t)=\int_0^\infty H_t(v)\,dv =(d-1)\int_0^{f(t)}r^{d-2}T(t,r)\,dr.
\end{equation}
Set $F=(1-\beta)f(t_0)+\beta f(t_1)$. By concavity of $f$ we have that $F\ls f(t_\beta)$. Since $T\gr0$, we may restrict the last integral at $t_\beta$ to $(0,F)$. Substituting $r=\alpha F$ and using joint concavity of $T$ we see that
\begin{align*}
M(t_\beta) &\gr (d-1)F^{d-1}\int_0^1 \alpha ^{d-2}T(t_\beta,\alpha F)\,d\alpha\\
&\gr F^{d-1}\big[(1-\beta)m(t_0)+\beta m(t_1)\big],
\end{align*}
where in the last step we also made the change of variables $\alpha f(t_i)=y$, for $i=0,1$, and used \eqref{eq:M-double-tonelli}. This proves \eqref{eq:coupling}.

Finally, taking $d$-th roots in \eqref{eq:coupling} and applying the weighted form of H\"older's inequality with exponents $d/(d-1)$ and $d$ gives
$$M(t_\beta)^{1/d}\gr(1-\beta)M(t_0)^{1/d}+\beta M(t_1)^{1/d}.$$
Thus $M^{1/d}$ is concave, and hence continuous on $(a_1,a_2)$. Therefore, $M$ is also continuous there.
\end{proof}

\medskip

\noindent\textbf{\S~5.2. A consequence of concavity of truncated volumes.} In the setting of Proposition~\ref{prop:cap}, let
$$q=(1-s)^{1/d},\qquad \eta=\tau-\delta,\qquad\gamma=\frac{1-s\delta}{1-s}.$$
Observe that $$\gamma=\frac{1}{1-s}\int_{L \setminus C}U(y)\,dy=\frac{1}{1-s}\int_{L \setminus C}V(y)\,dy.$$ In particular,
\begin{equation}\label{eq:gamma}
\gamma>\tau,\quad \gamma>1,\quad \gamma=\delta+\frac{x}{1-s},\quad \gamma-\tau=\frac{x}{1-s}-\eta,
\end{equation}
where the first inequality follows from the fact that $U(y)>\tau$ for every $y \in L \setminus C$. For $t\in[a_1,a_2]$, define
$$W_0(t)=\int_{a_1}^t f(\xi)^{d-1}\,d\xi,\qquad W_1(t)=\int_{a_1}^t W_0(\xi)\,d\xi.$$
Notice that $$W_0(t)=\operatorname{vol}_d( L \cap \{U \ls t\}).$$ Therefore, $W_0(a_1)=0$, $W_0(a_2)=1$, and $W_0(\tau)=s$. Then, Tonelli's theorem  gives
\begin{align}\label{eq:W1}
W_1(t)&=\int_{a_1}^t\operatorname{vol}_d(L \cap \{U \ls \xi\})\, d\xi =\int_{a_1}^t\int_{L}\mathbf{1}_{\{U \ls \xi\}}\, dy \,d\xi\\
\nonumber &=\int_L \int_{a_1}^t\mathbf{1}_{\{U \ls\xi\}}\,d\xi\,dy=\int_L(t-U(y))_+\,dy.
\end{align}
Therefore,
$$ W_1(\tau)=\int_{L}(\tau-U(y))_+\,dy=\int_C(\tau-U(y))\,dy=s\eta.$$
We use two consequences of the Brunn--Minkowski inequality. First,
$g(t)=(1-W_0(t))^{1/d}$ is concave on $[a_1,a_2]$, by applying the inequality to the upper truncated bodies $L\cap\{U\gr t\}$. Second, extend $W_1$ to every $t\gr a_1$ by \eqref{eq:W1}. Then, the function $G(t)=W_1(t)^{1/(d+1)}$ is concave on $[a_1,\infty)$. Indeed, $W_1(t)$ is the $(d+1)$-dimensional volume of
$$E_t=\{(y,h):y\in L,\ 0\ls h\ls t-U(y)\},$$
and $(1-\beta)E_t+\beta E_{t'}\subseteq E_{(1-\beta)t+\beta t'}$ for every $t,t' \gr a_1$ and $0\ls\beta\ls1$.

The tangent to $G$ at the cut gives the cap estimate needed in Section~\ref{sec:scalar}. Its second derivative gives the comparison estimate needed in Section~\ref{sec:comparison}.

\begin{lemma}\label{lem:cone}
We have that
\begin{equation}\label{eq:cone3}
 \frac{x}{\eta}\gr\frac{d(1-s^{1/d})}{s^{1/d}}.
\end{equation}
Moreover, if we set $\theta(t)=W_1(t)/W_0(t)$ for every $t\in(a_1,a_2)$, then
\begin{equation}\label{eq:cone2}
\theta(\tau)=\eta,\qquad \theta'(t)\gr\frac1{d+1}.
\end{equation}
\end{lemma}

\begin{proof}
Since $\int_L U(y)\,dy=1$, we have $W_1(t)\gr t-1$. For the reverse estimate, use the tangent to $G$ at $\tau$, where $W_1(\tau)=s\eta$ and $W_1'(\tau)=s$. For every $t\gr\tau$ the concavity of $G$ gives
$$t-1\ls W_1(t)\ls s\eta\left(1+\frac{t-\tau}{(d+1)\eta}\right)^{d+1}.$$
To minimize the difference between the two outer expressions, choose $t$ so that the right-hand side has derivative one. With $r=s^{1/d}$ we get
$$t=\tau+(d+1)\eta(r^{-1}-1),\qquad \tau-1+(d+1)\eta(r^{-1}-1)\ls\frac{\eta}{r}.$$
Since $\tau-1=\eta-x$, the right-hand side inequality proves~\eqref{eq:cone3}.

Finally, $\theta(\tau)=\eta$. On $(a_1,a_2)$ we have $W_1'=W_0$ and $W_1''=f^{d-1}$. Therefore, since $G''\ls0$ by the concavity of $G$, we obtain 
$$W_1W_0'\ls\frac{d}{d+1}W_0^2,\qquad\theta'=1-\frac{W_1W_0'}{W_0^2}\gr\frac1{d+1}.$$
\end{proof}

\section{A comparison inequality for cumulative slice moments}\label{sec:comparison}

We continue with the notation of Section~\ref{sec:cap}. In particular,
$$q=(1-s)^{1/d},\qquad \eta=\tau-\delta,\qquad \gamma=\frac{1-s\delta}{1-s},$$
where $s$ is the cap volume and $\delta$ is the common cap mean of $U$ and $V$. The next estimate extends \cite[Lemma 6.2]{Aiger}. We first derive a differential inequality for the cumulative moment directly from Lemma~\ref{lem:coupling}. We then use \eqref{eq:cone2} to show that the difference between the two sides of the desired bound, after clearing denominators, has a fixed sign.

\begin{proposition}\label{prop:comp}
Set $c_d=d+1-\frac{d(d-1)}{d+2}q$. Then,
\begin{equation}\label{eq:momentineq}
 \frac{\gamma}{\delta}-\frac{\gamma-\tau}{\eta}<c_d.
\end{equation}
\end{proposition}

\begin{proof}
Let $N(t)=\int_{a_1}^t M(\xi)\,d\xi$ for $t\in [a_1,a_2]$. Then by \eqref{eq:moments}, $N(a_1)=0$, $N(\tau)=s\delta$, 
and $N'(t)=M(t)$ for every $t\in(a_1,a_2)$. By concavity of $g=(1-W_0)^{1/d}$, the function
$$-g'(t)=\frac{1}{d}\left(\frac{f(t)}{g(t)}\right)^{d-1}$$
is non-decreasing. This implies that $f/g$ is non-decreasing. Since $g(\xi)\ls1$ for every $\xi \in(a_1,a_2)$, we have
\begin{equation}\label{eq:ratio-monotonicity}
 f(r)\gr g(r)\frac{f(\xi)}{g(\xi)}\gr g(r)f(\xi),
 \qquad a_1<\xi\ls\tau<r<a_2.
\end{equation}
Fix $a_1<t\ls\tau<r<a_2$ and $0<\beta<1$, and set $t_\beta=(1-\beta)t+\beta r$. Integrating \eqref{eq:coupling} after the affine change of variables $\xi\mapsto(1-\beta)\xi+\beta r$ and using $M\gr0$ and \eqref{eq:ratio-monotonicity}, we obtain
\begin{align*}
N(t_\beta)&\gr(1-\beta)\int_{a_1}^t M((1-\beta)\xi+\beta r)\,d\xi\\
&\gr(1-\beta)(1-\beta+\beta g(r))^{d-1}\big[(1-\beta)N(t)+\beta m(r)W_0(t)\big].
\end{align*}
Subtracting $N(t)$, dividing by $\beta$, and letting $\beta\to 0^+$ we get
\begin{equation}\label{eq:first-differential}
(r-t)N'(t)+[d+1-(d-1)g(r)]N(t)\gr m(r)W_0(t).
\end{equation}
Observe that, by \eqref{eq:moments},
$$\int_\tau^{a_2}rf(r)^{d-1}\,dr=\int_\tau^{a_2}m(r)f(r)^{d-1}\,dr=(1-s)\gamma,$$
while
$$\int_\tau^{a_2}g(r)f(r)^{d-1}\,dr=\int_\tau^{a_2}(1-W_0(r))^{1/d}W_0'(r)\,dr=\frac{d}{d+1}(1-s)q.$$
Thus, multiplying \eqref{eq:first-differential} by $f(r)^{d-1}$, integrating over $(\tau,a_2)$ and dividing by $1-s$, we obtain
\begin{equation}\label{eq:ode}
(\gamma-t)N'(t)+\zeta N(t)\gr\gamma W_0(t),\qquad a_1<t\ls\tau, \qquad \zeta=d+1-\frac{d(d-1)}{d+1}q.
\end{equation}
To prove \eqref{eq:momentineq}, set $Y(t)=\gamma-t$ and
$$X(t)=(Y(t)+c_d\theta(t))N(t)-\gamma W_1(t).$$
At the cut we have $X(\tau)=s[(\gamma-\tau+c_d\eta)\delta-\gamma\eta]$, so it suffices to show that $X(\tau)>0$. Also $X$ extends continuously to $a_1$, with $X(a_1)=0$, since $N(a_1)=W_1(a_1)=0$ and $0<\theta(t)\ls t-a_1$. The last inequality follows from the fact that $W_0$ is non-decreasing, which implies that $W_1(t) \ls (t-a_1)W_0(t)$.

We show that $X'(t)>0$ whenever $a_1<t\ls\tau$ and $X(t)\ls0$. First, by \eqref{eq:ode} and \eqref{eq:cone2},
\begin{align*}
X'&=YN'-\gamma W_0+c_d\theta N'+(c_d\theta'-1)N\\
&\gr c_d\theta N'+(c_d\theta'-1-\zeta)N\gr c_d(\theta N'-N),
\end{align*}
where in the last step we use the fact that 
$$c_d\left(1+\frac{1}{d+1}\right)=1+\zeta.$$ 
If $X(t)\ls0$, then $W_1=\theta W_0$ and \eqref{eq:ode} give
$$YN'\gr\gamma W_0-\zeta N\gr\left(\frac{Y}{\theta}+c_d-\zeta\right)N>\frac{Y}{\theta}N,$$
because $$c_d-\zeta=\frac{d(d-1)q}{(d+1)(d+2)}>0.$$ Moreover, since $V$ is affine, non-negative on $L$ and not
constant, it is positive almost everywhere on the set $L\cap\{U\ls t\}$,
which has positive volume. Hence $N(t)>0$. Since $Y(t)>0$, we obtain $\theta(t)N'(t)>N(t)$, 
which implies that $X'(t)>0$ whenever $X(t)\ls0$.

If $X(\tau)\ls0$, then $X$ attains its minimum on $[a_1,\tau]$ at some $t\in(a_1,\tau]$ with $X(t)\ls0$. At such a point $X'(t)\ls0$ by the left derivative, which is a contradiction. This proves \eqref{eq:momentineq}.
\end{proof}

\section{The scalar inequality}\label{sec:scalar}

We prove Proposition~\ref{prop:cap} by contradiction. Recall that $x=1-\delta$, $\eta=\tau-\delta$, and $q=(1-s)^{1/d}$. Assume that
\begin{equation}\label{eq:contradiction}
\eta\gr\frac{1-x^d}{d x^{d-1}}.
\end{equation}
Let $z=1-x^d\in(0,1)$ and set $r=s^{1/d}$. Then,
$$\frac{\eta}{x}\gr\frac{1-x^d}{d x^d}=\frac{z}{d(1-z)}.$$
The bound from \eqref{eq:cone3} gives
$$\frac{\eta}{x}\ls\frac{r}{d(1-r)}.$$
Since $t\mapsto t/(1-t)$ is increasing on $(0,1)$, these inequalities imply $z\ls r$. Hence
\begin{equation}\label{eq:constraints}
z\ls s^{1/d},\qquad q^d=1-s\ls1-z^d.
\end{equation}
Using \eqref{eq:gamma}, \eqref{eq:contradiction} and the fact that $\delta=1-x$, we obtain
\begin{equation*}
\frac{\gamma}{\delta}-\frac{\gamma-\tau}{\eta}=2+\frac{x}{1-s}\left(\frac1\delta-\frac1\eta\right)\gr 2+\frac1{q^d}\left(\frac{x}{1-x}
-\frac{dx^d}{1-x^d}\right).
\end{equation*}
Consequently, by Proposition~\ref{prop:comp}, we have
$$2+\frac{\psi_d(x)}{q^d}<c_d,\quad\text{where}\;\ \psi_d(x)=\frac{x}{1-x}-\frac{d x^d}{1-x^d}.$$
Since
$$c_d-2=(d-1)\left(1-\frac{d}{d+2}q\right),$$
we obtain
\begin{equation}\label{eq:scalar}
\psi_d(x)<R_d(q),\quad\text{where}\;\  R_d(q)=(d-1)\left(1-\frac{d}{d+2}q\right)q^d.
\end{equation}
The next lemma contradicts \eqref{eq:scalar} under the constraints \eqref{eq:constraints}.

\begin{lemma}\label{lem:scalar}
Let $d\gr3$ and let $0<x,q<1$ satisfy $q^d\ls1-(1-x^d)^d$. Then we have
$$R_d(q)\ls\frac{2\sqrt{2d}}{d+2}\,\psi_d(x)<\psi_d(x).$$
\end{lemma}

\begin{proof}Set $y=x^{d/2}$. The geometric mean of $x,x^2,\ldots,x^{d-1}$ is $y$, so the arithmetic--geometric mean inequality gives
\begin{equation}\label{eq:AMGM}
\psi_d(x) =\frac{\sum_{j=1}^{d-1}x^j-(d-1)y^2}{1-y^2}\gr(d-1)\frac{y-y^2}{1-y^2}=(d-1)\frac{y}{1+y}.
\end{equation}
To bound $q^{d/2}$ in terms of the same ratio, set $z=1-y^2$. By hypothesis,
$$\frac{1+y^2}{y^2}\,q^d\ls\frac{1+y^2}{y^2}(1-z^d)=\sum_{j=0}^{d-1}z^j+1-z^d\ls d.$$
For the last inequality, since $0<z<1$, we have
\begin{align*}
\sum_{j=0}^{d-1}z^j+1-z^d &=2+\sum_{j=1}^{d-2}z^j+z^{d-1}(1-z)\\
&\ls 2+\sum_{j=1}^{d-2}z^j+(1-z)=3+\sum_{j=2}^{d-2}z^j\ls d,
\end{align*}
where the last sum is zero if $d=3$.

As $(1+y)^2\ls2(1+y^2)$, we obtain
$$q^{d/2}\ls\frac{\sqrt d\,y}{\sqrt{1+y^2}}\ls\sqrt{2d}\,\frac{y}{1+y}.$$

Finally, Bernoulli's inequality gives $1+\frac d2(1-q)\ls q^{-d/2}$. Hence, using \eqref{eq:AMGM},
$$R_d(q)=\frac{2(d-1)}{d+2}\left(1+\frac d2(1-q)\right)q^d\ls\frac{2(d-1)}{d+2}q^{d/2}\ls\frac{2\sqrt{2d}}{d+2}\,\psi_d(x).$$
The last coefficient is strictly less than one because $(d+2)^2-8d=(d-2)^2>0$.
\end{proof}

By \eqref{eq:constraints}, the hypotheses of Lemma~\ref{lem:scalar} are satisfied. Its conclusion contradicts \eqref{eq:scalar}. Thus \eqref{eq:contradiction} is false, and Proposition~\ref{prop:cap} follows.

\section{Proof completion and further questions}\label{sec:end}

We are now ready to prove Theorem~\ref{th:main}. We first state the following consequence of Proposition~\ref{prop:cap},
which may be of independent interest.

\begin{corollary}\label{cor:centroid}
Let $d \geq 3$ and $K$ be a convex body in $\mathbb R^d$. For every $s\in(0,1)$, let $B_s(K)$ be the convex hull of
the centroids of the caps of $K$ of volume $s\operatorname{vol}_d(K)$, and set $v_K(s)=\operatorname{vol}_d(B_s(K))$.
Then $v_K$ is continuously differentiable on $(0,1)$ and
$$v_K(s)-sv_K'(s)<\operatorname{vol}_d(K),\quad 0<s<1.$$
\end{corollary}

\begin{proof}
Since $B_s(TK)=TB_s(K)$ for every invertible affine map $T:\mathbb R^d\to\mathbb R^d$, the function
$$s\mapsto\frac{v_K(s)}{\operatorname{vol}_d(K)}$$
is affinely invariant. Thus we may assume that $\operatorname{vol}_d(K)=1$ and that the centroid of $K$ is the origin.

By Proposition~\ref{prop:radial}, $v_K$ is continuously differentiable on $(0,1)$. Moreover, by Proposition~\ref{prop:cap}
we have
$$\lambda(u,s)^d h_s(u)>(d+1)h_s(u)-dt(u,s)$$
for every $u\in S^{d-1}$ and $0<s<1$. Consequently, the integrand in \eqref{eq:radial} is strictly positive, and hence
$$1-v_K(s)+sv_K'(s)>0,$$
as claimed.
\end{proof}

\begin{proof}[Proof of Theorem~$\ref{th:main}$] By affine invariance, we may assume that $\operatorname{vol}_d(K)=1$ and that the centroid of $K$
is the origin. Recall that $v(s)=\operatorname{vol}_d(B_s(K))$. By Corollary~\ref{cor:centroid},
$$Q(s)=v(s)-sv'(s)<1,\quad 0<s\ls\frac{1}{2}.$$
Now, applying Proposition~\ref{prop:fold} we get
$$\mathbb E f_0(P_{n+1})-\mathbb E f_0(P_n)>L_{n,d}>0$$
for every $n\gr d+1$, which proves \eqref{eq:main}.

Finally, the equivalence of \eqref{eq:main} and~\eqref{eq:missing} follows immediately from Efron's identity~\eqref{eq:efron}.
\end{proof}

\medskip

\noindent\textbf{\S~8.1. Further questions}

\medskip

A natural question is whether the expected number of $k$-dimensional faces is strictly increasing in $n$ for every $1\ls k\ls d-1$. Observe that, by the
Dehn--Sommerville relations (see e.g. \cite{Ziegler}), for every simplicial $4$-dimensional polytope we have
$$f_1=f_0+f_3,\qquad f_2=2f_3,$$
while for every simplicial $5$-dimensional polytope we have
$$f_1=3f_0+\frac12f_4-6,\qquad f_2=2f_0+2f_4-4,\qquad f_3=\frac52f_4.$$
Thus, in both dimensions, in view of Theorem~\ref{th:main}, it suffices to establish strict monotonicity of the expected number
of facets. We refer to \cite{Bonnet,KT} for monotonicity results concerning special classes of probability distributions.

For fixed $d\gr3$, the lower bound in \eqref{eq:main} is exponentially small as $n\to\infty$. It would be interesting
to determine the optimal order of
$$\inf_K\left\{\mathbb E f_0(P_{n+1})-\mathbb E f_0(P_n)\right\}$$
as $n\to\infty$, where the infimum is taken over all convex bodies $K$ in $\mathbb R^d$. In view of \eqref{eq:deltaidentity},
sharper lower bounds for $1-Q(s)$ give improved lower bounds for the vertex increment.

Finally, one may ask whether the monotonicity of the expected number of vertices extends to the class of full-dimensional
log-concave probability measures on $\mathbb R^d$, $d\gr2$. Although Efron's identity extends to this setting in the form
$$\mathbb E f_0(P_n)=n\big(1-\mathbb E\mu(P_{n-1})\big),$$
the argument of Section~\ref{sec:lift} yields a representation of the expected volume of $P_n$. It would be interesting to
obtain an analogous representation for $\mathbb E\mu(P_n)$.

\bigskip

\noindent \textbf{Acknowledgement.} The second named author acknowledges support by a PhD scholarship from the National Technical University of Athens.
We thank A.~Giannopoulos for helpful discussions.

\bigskip 

\noindent\textbf{Declaration of AI assistance.} The authors acknowledge the assistance of ChatGPT (OpenAI): this included mathematical discussions,
proof checking and suggestions on the presentation. The authors are responsible for all the statements, proofs and references.


\bigskip 

\medskip

\noindent\textbf{2020 Mathematics Subject Classification.}
Primary 52A22, 60D05; Secondary 52A15, 52B05, 52A40.

\smallskip

\noindent\textbf{Keywords.} Random polytopes, expected face numbers, Efron's identity, cap centroid bodies, lift zonoids, Brunn--Minkowski inequality.

\bigskip

\noindent \textsc{Minas \ Pafis}: Department of Mathematics, National and Kapodistrian University of Athens, Panepistimioupolis 157-84,
Athens, Greece.

\smallskip

\noindent \textit{E-mail:} \texttt{mipafis@math.uoa.gr}

\bigskip

\noindent \textsc{Natalia \ Tziotziou}: School of Applied Mathematical and Physical Sciences, National Technical University of Athens, Department of Mathematics, Zografou Campus, GR-157 80, Athens, Greece.

\smallskip

\noindent \textit{E-mail:} \texttt{tziotziounatalia@mail.ntua.gr}

\end{document}